\documentclass{conm-p-l}
\usepackage{amssymb}

\usepackage{amsfonts}
\usepackage{eucal}
\usepackage{upgreek}
\begin{document}

\font\eightrm=cmr8
\font\eightit=cmti8
\font\eighttt=cmtt8
\font\tensans=cmss10
\def\emp{\text{\tensans\O}}
\def\tci
{\hbox{\hskip1.8pt$\rightarrow$\hskip-11.5pt$^{^{C^\infty}}$\hskip-1.3pt}}
\def\nft
{\hbox{$n$\hskip3pt$\equiv$\hskip4pt$5$\hskip4.4pt$($mod\hskip2pt$3)$}}
\def\bbR{\mathrm{I\!R}}
\def\rto{\bbR\hskip-.5pt^2}
\def\rtr{\bbR\hskip-.7pt^3}
\def\rfo{\bbR\hskip-.7pt^4}
\def\rn{\bbR^{\hskip-.6ptn}}
\def\mr{\bbR^{\hskip-.6ptm}}
\def\bbZ{\mathsf{Z\hskip-4ptZ}}
\def\bbRP{\text{\bf R}\text{\rm P}}
\def\bbC{{\mathchoice {\setbox0=\hbox{$\displaystyle\rm C$}\hbox{\hbox
to0pt{\kern0.4\wd0\vrule height0.9\ht0\hss}\box0}}
{\setbox0=\hbox{$\textstyle\rm C$}\hbox{\hbox
to0pt{\kern0.4\wd0\vrule height0.9\ht0\hss}\box0}}
{\setbox0=\hbox{$\scriptstyle\rm C$}\hbox{\hbox
to0pt{\kern0.4\wd0\vrule height0.9\ht0\hss}\box0}}
{\setbox0=\hbox{$\scriptscriptstyle\rm C$}\hbox{\hbox
to0pt{\kern0.4\wd0\vrule height0.9\ht0\hss}\box0}}}}
\def\bbQ{{\mathchoice {\setbox0=\hbox{$\displaystyle\rm Q$}\hbox{\raise
0.15\ht0\hbox to0pt{\kern0.4\wd0\vrule height0.8\ht0\hss}\box0}}
{\setbox0=\hbox{$\textstyle\rm Q$}\hbox{\raise
0.15\ht0\hbox to0pt{\kern0.4\wd0\vrule height0.8\ht0\hss}\box0}}
{\setbox0=\hbox{$\scriptstyle\rm Q$}\hbox{\raise
0.15\ht0\hbox to0pt{\kern0.4\wd0\vrule height0.7\ht0\hss}\box0}}
{\setbox0=\hbox{$\scriptscriptstyle\rm Q$}\hbox{\raise
0.15\ht0\hbox to0pt{\kern0.4\wd0\vrule height0.7\ht0\hss}\box0}}}}
\def\bbQ{{\mathchoice {\setbox0=\hbox{$\displaystyle\rm Q$}\hbox{\raise
0.15\ht0\hbox to0pt{\kern0.4\wd0\vrule height0.8\ht0\hss}\box0}}
{\setbox0=\hbox{$\textstyle\rm Q$}\hbox{\raise
0.15\ht0\hbox to0pt{\kern0.4\wd0\vrule height0.8\ht0\hss}\box0}}
{\setbox0=\hbox{$\scriptstyle\rm Q$}\hbox{\raise
0.15\ht0\hbox to0pt{\kern0.4\wd0\vrule height0.7\ht0\hss}\box0}}
{\setbox0=\hbox{$\scriptscriptstyle\rm Q$}\hbox{\raise
0.15\ht0\hbox to0pt{\kern0.4\wd0\vrule height0.7\ht0\hss}\box0}}}}
\def\dimr{\dim_{\hskip.4pt\bbR\hskip-1.2pt}\w}
\def\dimc{\dim_{\hskip.4pt\bbC\hskip-1.2pt}\w}
\def\aff{\mathrm{A\hn f\hh f}\hs}
\def\cx{C\hskip-2pt_x\w}
\def\cy{C\hskip-2pt_y\w}
\def\cz{C\hskip-2pt_z\w}
\def\hyp{\hskip.5pt\vbox
{\hbox{\vrule width3ptheight0.5ptdepth0pt}\vskip2.2pt}\hskip.5pt}
\def\ns{\nabla\hskip-2.7pt_}
\def\er{r}
\def\es{s}
\def\df{d\hskip-.8ptf}
\def\dz{\mathcal{D}}
\def\dzp{\dz^\perp}
\def\fv{\mathcal{F}}
\def\gr{\mathcal{G}}
\def\fvp{\fv_{\nrmh p}}
\def\wv{\mathcal{W}}
\def\vt{{\tau\hskip-4.55pt\iota\hskip.6pt}}
\def\tv{\mathcal{T}}
\def\vr{\mathcal{V}}
\def\xs{J}
\def\xl{S}
\def\cs{\mathcal{B}}
\def\zy{\mathcal{Z}}
\def\vtx{\vt_{\nh x}}
\def\fh{f}
\def\g{\mathtt{g}}
\def\rc{\theta}
\def\jm{\mathcal{I}}
\def\ke{\mathcal{K}}
\def\xc{\mathcal{X}_c}
\def\lz{\mathcal{L}}
\def\dla{\mathcal{D}_{\hskip-2ptL}^*}
\def\Lie{\pounds}
\def\lv{\Lie\hskip-1.2pt_v\w}
\def\lo{\lz_0}
\def\xe{\mathcal{E}}
\def\eo{\xe_0}
\def\lsq{\mathsf{[}}
\def\rsq{\mathsf{]}}
\def\hga{\hskip2.3pt\widehat{\hskip-2.3pt\gamma\hskip-2pt}\hskip2pt}
\def\hm{\hskip1.9pt\widehat{\hskip-1.9ptM\hskip-.2pt}\hskip.2pt}
\def\hg{\hskip.9pt\widehat{\hskip-.9pt\g\hskip-.9pt}\hskip.9pt}
\def\hna{\hskip.2pt\widehat{\hskip-.2pt\nabla\hskip-1.6pt}\hskip1.6pt}
\def\hdz{\hskip.9pt\widehat{\hskip-.9pt\dz\hskip-.9pt}\hskip.9pt}
\def\hdp{\hskip.9pt\widehat{\hskip-.9pt\dz\hskip-.9pt}\hskip.9pt^\perp}
\def\hmt{\hskip1.9pt\widehat{\hskip-1.9ptM\hskip-.5pt}_t}
\def\hmz{\hskip1.9pt\widehat{\hskip-1.9ptM\hskip-.5pt}_0}
\def\hmp{\hskip1.9pt\widehat{\hskip-1.9ptM\hskip-.5pt}_p}
\def\hk{\hskip1.5pt\widehat{\hskip-1.5ptK\hskip-.5pt}\hskip.5pt}
\def\hq{\hskip1.5pt\widehat{\hskip-1.5ptQ\hskip-.5pt}\hskip.5pt}
\def\txm{{T\hskip-2.9pt_x\w\hn M}}
\def\tyhm{{T\hskip-3.5pt_y\w\hm}}
\def\q{q}
\def\bq{\hat q}
\def\p{p}
\def\w{^{\phantom i}}
\def\x{u}
\def\y{v}
\def\vp{{\tau\hskip-4.55pt\iota\hskip.6pt}}
\def\evp{{\tau\hskip-3.55pt\iota\hskip.6pt}}
\def\vd{\vt\hh'}
\def\vdx{\vd{}\hskip-4.5pt_x}
\def\bz{b\hh}
\def\fe{F}
\def\fy{\phi}
\def\vl{\Lambda}
\def\hy{\mathcal{V}}
\def\vh{h}
\def\bc{C}
\def\mv{V}
\def\vo{V_{\nnh0}}
\def\ao{A_0}
\def\bo{B_0}
\def\uv{\mathcal{U}}
\def\sv{\mathcal{S}}
\def\svp{\sv_p}
\def\xv{\mathcal{X}}
\def\xvp{\xv_p}
\def\yv{\mathcal{Y}}
\def\yvp{\yv_p}
\def\zv{\mathcal{Z}}
\def\zvp{\zv_p}
\def\cv{\mathcal{C}}
\def\dy{\mathcal{D}}
\def\nv{\mathcal{N}}
\def\iv{\mathcal{I}}
\def\gkp{\Sigma}
\def\ret{\sigma}
\def\taw{\uptau}
\def\hs{\hskip.7pt}
\def\hh{\hskip.4pt}
\def\hn{\hskip-.4pt}
\def\nh{\hskip-.7pt}
\def\nnh{\hskip-1pt}
\def\hrz{^{\hskip.5pt\text{\rm hrz}}}
\def\vrt{^{\hskip.2pt\text{\rm vrt}}}
\def\vt\vp{\varTheta}
\def\mtr{\Theta}
\def\op{\varTheta}
\def\vg{\varGamma}
\def\my{\mu}
\def\ny{\nu}
\def\gy{\lambda}
\def\lp{\lambda}
\def\ax{\alpha}
\def\lf{\widetilde{\lp}}
\def\bx{\beta}
\def\ay{a}
\def\by{b}
\def\cy{{y}}
\def\gp{\mathrm{G}}
\def\hp{\mathrm{H}}
\def\kp{\mathrm{K}}
\def\gm{\gamma}
\def\Gm{\Gamma}
\def\Lm{\Lambda}
\def\Dt{\Delta}
\def\dg{\Delta}
\def\sj{\sigma}
\def\lg{\langle}
\def\rg{\rangle}
\def\lr{\langle\hh\cdot\hs,\hn\cdot\hh\rangle}
\def\vs{vector space}
\def\rvs{real vector space}
\def\vf{vector field}
\def\tf{tensor field}
\def\tvn{the vertical distribution}
\def\dn{distribution}
\def\pt{point}
\def\tc{tor\-sion\-free connection}
\def\ea{equi\-af\-fine}
\def\rt{Ric\-ci tensor}
\def\pde{partial differential equation}
\def\pf{projectively flat}
\def\pfs{projectively flat surface}
\def\pfc{projectively flat connection}
\def\pftc{projectively flat tor\-sion\-free connection}
\def\su{surface}
\def\sco{simply connected}
\def\psr{pseu\-\hbox{do\hs-}Riem\-ann\-i\-an}
\def\inv{-in\-var\-i\-ant}
\def\trinv{trans\-la\-tion\inv}
\def\feo{dif\-feo\-mor\-phism}
\def\feic{dif\-feo\-mor\-phic}
\def\feicly{dif\-feo\-mor\-phi\-cal\-ly}
\def\Feicly{Dif-feo\-mor\-phi\-cal\-ly}
\def\diml{-di\-men\-sion\-al}
\def\prl{-par\-al\-lel}
\def\skc{skew-sym\-met\-ric}
\def\sky{skew-sym\-me\-try}
\def\Sky{Skew-sym\-me\-try}
\def\dbly{-dif\-fer\-en\-ti\-a\-bly}
\def\cs{con\-for\-mal\-ly symmetric}
\def\cf{con\-for\-mal\-ly flat}
\def\ls{locally symmetric}
\def\ecs{essentially con\-for\-mal\-ly symmetric}
\def\rr{Ric\-ci-re\-cur\-rent}
\def\kf{Kil\=ling field}
\def\om{\omega}
\def\vol{\varOmega}
\def\og{\varOmega\hs}
\def\dv{\delta}
\def\ve{\varepsilon}
\def\zt{\zeta}
\def\kx{\kappa}
\def\mf{manifold}
\def\mfd{-man\-i\-fold}
\def\bmf{base manifold}
\def\bd{bundle}
\def\tbd{tangent bundle}
\def\ctb{cotangent bundle}
\def\bp{bundle projection}
\def\prc{pseu\-\hbox{do\hs-}Riem\-ann\-i\-an metric}
\def\prd{pseu\-\hbox{do\hs-}Riem\-ann\-i\-an manifold}
\def\Prd{pseu\-\hbox{do\hs-}Riem\-ann\-i\-an manifold}
\def\npd{null parallel distribution}
\def\pj{-pro\-ject\-a\-ble}
\def\pd{-pro\-ject\-ed}
\def\lcc{Le\-vi-Ci\-vi\-ta connection}
\def\vb{vector bundle}
\def\vbm{vec\-tor-bun\-dle morphism}
\def\kerd{\text{\rm Ker}\hskip2.7ptd}
\def\ro{\rho}
\def\sy{\sigma}
\def\ts{total space}
\def\pmb{\pi}
\def\pl{\partial}
\def\cro{\overline{\hskip-2pt\pl}}
\def\ddb{\pl\hskip1.7pt\cro}
\def\dbd{\cro\hskip-.3pt\pl}
\def\od{Ol\-szak distribution}
\def\qt{\mathcal{E}}
\def\dzxp{\dz\hskip-.3pt_x{}\hskip-4.2pt^\perp}
\def\dzxa{\dz\hskip-.3pt_x{}\hskip-4.2pt^*}
\def\kw{\text{\rm Ker}\hskip2ptW}
\def\gm{\gamma}
\def\rd{d}
\def\mpdp{\hbox{$-$\hskip1pt$+$\hskip1pt$\dots$\hskip1pt$+$}}
\def\dxa{\mathcal{D}_{\hskip-1.3ptx}^*}
\def\hy{\mathcal{V}}
\def\bs{\varSigma}
\def\im{\varPhi}
\def\tb{T\hskip-.3pt\bs}
\def\ri{{\rho}}
\def\sy{symmetric}
\def\tcb{{T_{\hskip-.6pt\cy}\bs}}
\def\tab{{T\hskip.2pt^*\hskip-2pt\bs}}

\newtheorem{theorem}{\bf Theorem}[section] 
\newtheorem{proposition}[theorem]{\bf Proposition} 
\newtheorem{lemma}[theorem]{\bf Lemma} 
\newtheorem{corollary}[theorem]{\bf Corollary} 
  
\theoremstyle{definition} 
  
\newtheorem{defn}[theorem]{Definition} 
\newtheorem{notation}[theorem]{Notation} 
\newtheorem{example}[theorem]{Example} 
\newtheorem{conj}[theorem]{Conjecture} 
\newtheorem{prob}[theorem]{Problem} 
  
\theoremstyle{remark} 
  
\newtheorem{remark}[theorem]{\bf Remark}

\title[Ric\-ci-re\-cur\-rent ECS manifolds]{Ric\-ci-re\-cur\-rent ECS
manifolds}
\author[A. Derdzinski]{Andrzej Derdzinski} 
\address{Department of Mathematics, The Ohio State University, 
Columbus, OH 43210, USA} 
\email{andrzej@math.ohio-state.edu} 
\author[I.\ Terek]{Ivo Terek} 
\address{Department of Mathematics, 
University of California, Riverside, \
Riverside, CA 92521, USA}
\email{ivo.terek@ucr.edu}
\def\leftmark{A.\,Derdzinski \&\ I.\,Terek}
\def\rightmark{Ric\-ci-re\-cur\-rent ECS manifolds}

\begin{abstract}
We study a class of pseu\-do\hs-Riem\-ann\-i\-an manifolds 
of dimensions $\,n\ge4\,$ with nonzero parallel Weyl tensor that are also
Ric\-ci-re\-cur\-rent but not locally symmetric (often referred to as
Ric\-ci-re\-cur\-rent ECS manifolds), proving, in the compact
case, a topological structure theorem analogous to a result already known
for another such class, and pointing out that this theorem is
non-vac\-u\-ous, being illustrated by numerous examples. The local structure
of all ECS manifolds is already known, and has been described with the
aid of two quite different types of local models:
one is valid at generic points
for metrics which are also Ric\-ci-re\-cur\-rent, the other applies when
the Weyl tensor acting on bivectors has rank one. We provide a direct
geometric interpretation of the ingredients of the latter model, and
its description in terms of the former one for those ECS metrics which 
can be represented by both types of models.
\end{abstract}

\maketitle

\setcounter{section}{0}
\setcounter{theorem}{0}
\renewcommand{\theequation}{\arabic{section}.\arabic{equation}}
\renewcommand{\thetheorem}{\Alph{theorem}}
\section{Introduction}\label{in}
\setcounter{equation}{0}
ECS manifolds are pseu\-do\hs-Riem\-ann\-i\-an manifolds $\,(M\nh,g)\,$
of dimensions $\,n\ge4$ which have a nonzero parallel Weyl tensor
$\,W\hs$ without being locally symmetric \cite{derdzinski-roter-gp}.
Their local structure is completely understood \cite{derdzinski-roter-09}.

As first shown by Roter \cite[Corol\-lary~3]{roter} and 
\cite[Theorem~2]{derdzinski-roter-77}, 
ECS manifolds exist in every dimension $\,n\ge4$, 
and their metrics are all indefinite.

The {\it Ol\-szak distribution\/} $\,\mathcal{D}\hs$ of any given ECS manifold 
$\,(M\nh,g)$, discovered by Ol\-szak \cite{olszak}, is the vector
sub\-bun\-dle of $\,T\nh M\nh$, having as sections the vector fields $\,v$
such that $\,W(v'\nh,v''\nh,\,\cdot\,,\,\cdot\,)\,\wedge\,\xi\,=\,0\,$
for $\,\xi=g(v,\,\cdot\,)\,$ and all vector fields $\,v'\nh,v''$ or,
equivalently, the $\,2$-form 
$\,W(v'\nh,v''\nh,\,\cdot\,,\,\cdot\,)\,$ is $\,\wedge$-di\-vis\-i\-ble by
$\,\xi\,$ at points where $\,v\ne0$.
For the Ol\-szak distribution $\,\mathcal{D}\hs$ of an ECS manifold
$\,(M\nh,g)$,
\begin{equation}\label{npd}
\begin{array}{rl}
\mathrm{a)}&\mathcal{D}\,\mathrm{\ is\ a\ null\ parallel\ distribution\ 
of\ rank\ }\,d\hs\in\{1,2\}\,\mathrm{\ on\ }\,M\nh,\\
\mathrm{b)}&\mathcal{D}\,\mathrm{\nh\ contains,\nnh\ at\nh\ each\nh\ point,\nh\ the\nh\ image\
of\nh\ the\nh\ Ric\-ci\nh\ tensor\nh\ }\,\rho,
\end{array}
\end{equation}
with {\it rank\/} meaning fibre dimension: (\ref{npd}-a) is due to 
Ol\-szak \cite{olszak}, see also \cite[p.\,119]{derdzinski-roter-09}, and 
(\ref{npd}-b) appears in \cite[Lemma~2.2(b)]{derdzinski-roter-09}.
Since $\,\rho\ne0\,$ somewhere, or else 
local symmetry would follow, (\ref{npd}) gives 
\begin{equation}\label{max}
\mathrm{max}\hskip2.7pt\mathrm{rank}\hskip1.2pt\,\rho\,\in\hs\{1,2\}\,\mathrm{\
on\ every\ ECS\ manifold.}
\end{equation}
Every ECS metric with $\,\,d=1\,$ is Ric\-ci-re\-cur\-rent, in
the sense that, for every tangent vector field $\,v$, the Ric\-ci 
tensor $\,\rho\,$ and the covariant derivative $\,\ns v\w\rho\,$ are 
linearly dependent at each point \cite[p.\,66]{derdzinski-roter-09}. In fact, 
by (\ref{npd}), $\,\mathcal{D}\,$ contains the image of
$\,\ns v\w\rho\,$ for any vector field $\,v$, so that,
if $\,d=1$, the symmetry of both $\,\rho\,$ and $\,\ns v\w\rho$
implies their linear dependence at every point.

Thus, by (\ref{npd}) -- (\ref{max}),
for any ECS metric $\,g$, one 
of four cases occurs:
\begin{enumerate}
\item [{\rm(I)}] $g\,$ is Ric\-ci-re\-cur\-rent, $\,d=1$, and 
$\,\mathrm{max}\hskip2.7pt\mathrm{rank}\hskip1.2pt\,\rho=1$,
\item [{\rm(II)}] $g\,$ is Ric\-ci-re\-cur\-rent, $\,d=2$, and 
$\,\mathrm{max}\hskip2.7pt\mathrm{rank}\hskip1.2pt\,\rho=1$,
\item [{\rm(III)}] $g\,$ is non-Ric\-ci-re\-cur\-rent, $\,d=2$, and 
$\,\mathrm{max}\hskip2.7pt\mathrm{rank}\hskip1.2pt\,\rho=1$,
\item [{\rm(IV)}] $g\,$ is non-Ric\-ci-re\-cur\-rent, $\,d=2$, and 
$\,\mathrm{max}\hskip2.7pt\mathrm{rank}\hskip1.2pt\,\rho=2$.
\end{enumerate}
By \cite[Lemma~2.1(iii)]{derdzinski-roter-09} 
and \cite[Lemma 17.1]{derdzinski-roter-pf}, given on ECS manifolds
$\,(M\nh,g)$, 
\begin{equation}\label{weo}
d=2\,\,\mathrm{\ in\ (\ref{npd}}\hyp\mathrm{a)\ \ if\ and\ only\ if\
}\,\,W\nnh=\hs\ve\hskip1pt\omega\nh\otimes\omega
\end{equation}
for some $\,\ve=\pm\hs1\,$ and some parallel differential $\,2$-form
$\,\omega\,$ on $\,M\,$ defined, at each point, only up to a sign, and
having rank $\,2\,$ at every point. Then, obviously, $\,\mathcal{D}$
equals the image of $\,\omega$.

This paper focuses on ECS manifolds $\,(M\nh,g)\,$ with (II) such that
\begin{equation}\label{imr}
\begin{array}{l}
\mathrm{the\hh\ image\hh\ of\hh\ the\hh\ Ric\-ci\hh\ tensor\hh\
}\,\rho\,\mathrm{\hh\ is\ contained\hh\ in\hh\ a}\\
\mathrm{one}\hyp\mathrm{dimen\-sion\-al\hn\ null\hn\ parallel\hn\
distribution\ }\hs\mathcal{L}\hs\mathrm{\hn\ on\hn\ }M\nh.
\end{array}
\end{equation}
In any ECS manifold $\,(M\nh,g)\,$ of type (II),
\begin{equation}\label{alw}
\begin{array}{l}
\mathrm{one\ always\ has\ (\ref{imr})\ for\ }M\mathrm{\ replaced\ by\
the}\\
\mathrm{nonempty\ open\ set\ }\,M'\nh\subseteq M\,\mathrm{\
where\ \,}\rho\,\ne\,0.
\end{array}
\end{equation}
In fact, it is obvious that, if a con\-stant-rank 
symmetric $\,(0,2)\,$ tensor 
field on a manifold with a connection $\,\nabla\hs$ is recurrent
relative to $\,\nabla\nh$, then its image distribution
is $\,\nabla\nh$-par\-al\-lel. Therefore (\ref{alw}) follows from
(\ref{npd}) -- (\ref{max}). As a consequence of (\ref{alw}),
\begin{equation}\label{imp}
\mathrm{(II)\ implies\ (\ref{imr})\ when\ 
}\,\rho\ne0\,\mathrm{\ everywhere\ or\ }\,(M\nh,g)\,\mathrm{\ is\
real}\hyp\mathrm{an\-a\-lyt\-ic.}
\end{equation}
Under the assumption (\ref{imr}), by (\ref{npd}), 
we have the vec\-tor-bundle inclusions
\begin{equation}\label{icl}
\mathcal{L}\,\,\subseteq\,\mathcal{D}\hs\,\subseteq\,\hs\mathcal{D}^\perp
\subseteq\,
\mathcal{L}\nh^\perp\nnh.
\end{equation}
In the case (I), or (II) with (\ref{imr}), $\,\mathcal{D}\,$ (or,
$\,\mathcal{L}$) is a real-line bundle over $\,M\nh$, and hence so 
is the respective quotient $\,T\nh M/\mathcal{D}^\perp$ or 
$\,T\nh M/\mathcal{L}\nh^\perp\nnh$. By passing to a two-fold covering if
necessary, we may thus always assume that this quotient is trivial or, in
other words, require  $\,\mathcal{D}^\perp\nnh$ or 
$\,\mathcal{L}\nh^\perp$ to be trans\-ver\-sal\-ly o\-ri\-ent\-able.

In Section~\ref{pt} we prove the following result.
\begin{theorem}\label{maith}
Let\/ $\,(M\nh,g)\,$ be a compact ECS manifold of type\/ {\rm(II)} with\/ 
{\rm(\ref{imr})}. If\/ $\,\mathcal{L}\nh^\perp\nnh$ is
trans\-ver\-sal\-ly o\-ri\-ent\-able, for\/ $\,\mathcal{L}\,$ in\/
{\rm(\ref{imr})}, and\/ $\,(M\nh,g)\,$ is not lo\-cal\-ly
ho\-mo\-ge\-ne\-ous, then\/ $\,M$ must be dif\-feo\-mor\-phic to a bundle
over the circle in such a way that the fibres coincide with the leaves of\/
$\,\mathcal{L}\nh^\perp\nnh$.
\end{theorem}
By replacing, in Theorem~\ref{maith},
type (II) with type (I), $\,\mathcal{L}\,$
with $\,\mathcal{D}\nh$, and deleting the assumption that
$\,\rho\ne0$, one obtains
the assertion of \cite[Theorem A]{derdzinski-terek-tc}. What we call here 
`type (I)\nnh' is in \cite{derdzinski-terek-tc} referred to as {\it rank one}.

Both Theorem~\ref{maith} and the result of \cite{derdzinski-terek-tc} hold
non-vac\-uously. To be specific, compact ECS manifolds satisfying their
hypotheses, and hence conclusions, are known 
\cite{derdzinski-roter-10,derdzinski-terek-ne} to exist 
for \cite[Theorem A]{derdzinski-terek-tc} in all dimensions $\,n\ge5\,$ and, 
whenever $\,n\,$ is odd, also, according to \cite{derdzinski-terek-cl}, 
in the case of our Theorem~\ref{maith}. See Section~\ref{ra}.

By {\it pro\-ject\-a\-bil\-i\-ty\/} of a locally defined vector field in
a manifold along an in\-te\-gra\-ble distribution $\,\mathcal{V}\hs$ one
means its being $\,\pi$-pro\-ject\-a\-ble whenever
$\,\,U\subseteq M\,$ is an open
sub\-man\-i\-fold with a bundle projection $\,\pi:U\to\varSigma\,$ for which 
$\,\mathcal{V}\hs$ restricted to $\,\,U\,$ serves as the vertical
distribution $\,\kerd\pi$. A tor\-sion-free connection $\,\nabla\hs$ is then
said to be $\,\mathcal{V}\nnh${\it-pro\-ject\-a\-ble\/} if 
$\,\ns v\w w$ is pro\-ject\-a\-ble along $\,\mathcal{V}\hs$ for any
$\,\mathcal{V}\nh$-pro\-ject\-a\-ble local vector fields $\,v,w$.
The following two observations, established in Section~\ref{pp},
provide crucial steps in the proof of Theorem~\ref{maith}.
\begin{proposition}\label{pctbl}
The Le\-vi-Ci\-vi\-ta connection\/ $\,\nabla\hs$ of every ECS manifold\/
$\,(M\nh,g)$ is pro\-ject\-a\-ble along the Ol\-szak distribution\/
$\,\mathcal{D}\hs$ and, restricted to\/ $\,M'$ defined by\/
{\rm(\ref{alw})} in the case\/ {\rm(II)}, also
pro\-ject\-a\-ble along the distribution\/ $\,\mathcal{L}\,$ appearing
in\/ {\rm(\ref{imr})}. This is still true when\/ $\,\mathcal{D}\hs$
and\/ $\,\mathcal{L}\,$ are replaced by\/ $\,\mathcal{D}^\perp\nnh$ 
and\/ $\,\mathcal{L}\nh^\perp\nnh\nh$.
\end{proposition}
\begin{proposition}\label{rveqz}
With\/ $\,R\,$ and\/ $\,\rho\,$ denoting the curvature and Ric\-ci tensors
of any given ECS manifold, 
$\,R(v,\,\cdot\,,\,\cdot\,,\,\cdot\,)=0\,$ for all vectors\/
$\,v\,$ lying in the image of\/ $\,\rho\,$ at points where\/ 
$\,\mathrm{rank}\hskip1.2pt\,\rho\hs\le\nh1$. Note that, by\/ {\rm(\ref{max})},
$\,\mathrm{rank}\hskip1.2pt\,\rho\le2\,$ everywhere.

The condition\/ $\,\mathrm{rank}\hskip1.2pt\,\rho\hs\le\nh1\,$ is also
necessary,
in the sense that at any point where\/ $\,\mathrm{rank}\hskip1.2pt\,\rho=2\,$ 
some vector\/ $\,v\,$ in the image of\/ $\,\rho\,$ has\/ 
$\,R(v,\,\cdot\,,\,\cdot\,,\,\cdot\,)\ne0$.
\end{proposition}
In Section~\ref{lt} we prove two further results.

Theorem~\ref{rktwo} provides a 
comparison of two 
quite different
local descriptions of type (II) ECS metrics: one \cite{roter} valid
at generic points of all Ric\-ci-re\-cur\-rent ECS manifolds, the other 
\cite{derdzinski-roter-pf} applicable to all ECS metrics with $\,d=2$. For
this last class of ECS metrics, our Theorem~\ref{prjct} explains how  
the ingredients of the model examples in \cite{derdzinski-roter-pf} arise
from specific geometric invariants. More precisely, Theorem~\ref{prjct},
although derived rather easily from several results of
\cite{derdzinski-roter-pf}, constitutes a description,
more direct than that in 
\cite{derdzinski-roter-pf}, of the steps leading to the model.

\ \

\noindent{\bf Acknowledgements}.\nnh\ We\nh\  
thank\nh\ Barbara\nh\ Opozda\nh\ for\nh\ 
sharing\nh\  reference\nh\ \cite{opozda-ad}\nnh\ with\nh\ us.

\renewcommand{\thetheorem}{\thesection.\arabic{theorem}}
\section{Proofs of Propositions~\ref{pctbl} and~\ref{rveqz}}\label{pp}
\setcounter{equation}{0}
A tor\-sion\-free connection $\,\nabla\hs$ with the curvature tensor
$\,R\,$ on a manifold $\,M\,$ is pro\-ject\-a\-ble along an in\-te\-gra\-ble 
distribution $\,\mathcal{V}\hs$ if and only if
\begin{equation}\label{crc}
\begin{array}{l}
\mathcal{V}\,\hs\mathrm{\ is\ }\,\nabla\nh\hyp\mathrm{par\-al\-lel\ while,\ 
whenever\ }\hh\,v\hh\,\mathrm{\ is\ a\ section}\\
\mathrm{of\ }\,\mathcal{V}\nh\mathrm{,\ so\ is\
}\,R(v,w)w'\mathrm{\ for\ all\ vector\ fields\ }\,w,w'\nh.
\end{array}
\end{equation}
See, e.g., \cite[formula (2.5)]{derdzinski-pc}.
In the case of the Le\-vi-Ci\-vi\-ta connection $\,\nabla\hs$ of a
pseu\-\hbox{do\hs-}Riem\-ann\-i\-an metric, this easily
implies, cf.\ \cite[formula (3.1)]{derdzinski-masood}, that 
$\,\mathcal{V}\nh$-pro\-ject\-a\-bil\-i\-ty of $\,\nabla\hh$ is 
equivalent to its $\,\mathcal{V}^\perp\nnh$-pro\-ject\-a\-bil\-i\-ty.

It thus suffices to establish Proposition~\ref{pctbl} for
$\,\mathcal{D}\,$ and $\,\mathcal{L}$, as the final clause will then follow
from the above sentence. Referring to $\,\mathcal{L}$, we
implicitly assume (II) in the Introduction, and restrict our
consideration to points where $\,\rho\ne0$.

For the metric, curvature, Ric\-ci and Weyl tensors
$\,g,R,\rho,W\nnh$ of an ECS manifolds of any dimension $\,n\ge4$,
and its scalar curvature $\,\mathrm{s}$, 
by \cite[Lemma~2.2(c)(d)]{derdzinski-roter-09},
\begin{equation}\label{sez}
\mathrm{s}=0\,\mathrm{\ identically,}\quad R
=W\nnh+(n-2)^{-\nnh1}\nh g\wedge\rho,\quad W(v,\,\cdot\,,\,\cdot\,,\,\cdot\,)
=0
\end{equation}
whenever $\,v\,$ is a section of $\,\mathcal{D}\,$ including -- cf.\ 
(\ref{icl}) -- the case of sections of $\,\mathcal{L}$, with  
$\,\wedge\,$ standing for the Kul\-kar\-ni-No\-mi\-zu product.
If $\,\mathcal{V}\hs$ denotes either $\,\mathcal{D}\,$ and $\,\mathcal{L}$,\
\begin{equation}\label{rhv}
\rho(v'\nh,\,\cdot\,)=\rho(v,\,\cdot\,)=R(v,\,\cdot\,,v'\nh,\,\cdot\,)
=0\,\mathrm{\ for\ sections\ }\,v\,\mathrm{\ of\ }\,\mathcal{V}\hs\mathrm{\
and\ }\,v'\mathrm{\ of\ }\,\mathcal{V}^\perp\nnh.
\end{equation}
Namely, the kernel of $\,\rho\,$ contains $\,\mathcal{V}^\perp$ 
since, by (\ref{npd}-b), its image is contained in $\,\mathcal{V}\nh$,
proving the first vanishing relation and, consequently,
due to (\ref{icl}), also
the second one, while the last one is then obvious from (\ref{sez}).
The curvature equality of (\ref{rhv}) being nothing else than
the one in (\ref{crc}), Proposition~\ref{pctbl} follows, as 
$\,\mathcal{V}\hs$ is parallel in view of (\ref{npd}-a) and
(\ref{imr}) -- (\ref{alw}).

In Proposition~\ref{rveqz}, fix a point $\,z\,$ and a vector $\,v\,$
in the image of $\,\rho\,$ at $\,z$. Then
\begin{equation}\label{gvs}
2(n-2)R(v,u,\,\cdot\,,\,\cdot\,)
=2[\hh g\wedge\rho](v,u,\,\cdot\,,\,\cdot\,)
=\xi\wedge\rho(u,\,\cdot\,)\,\mathrm{\ for\ }\,\xi=g(v,\,\cdot\,)
\end{equation}
and any vector $\,u\,$ at $\,z$, 
due to the first part of (\ref{rhv}) combined with (\ref{sez}) 
and the line following (\ref{sez}). If $\,\mathrm{rank}\hskip1.2pt\,\rho=1\,$
at $\,z\,$ and $\,v\,$ is nonzero, $\,\rho=c\hs\hh\xi\nh\otimes\xi\,$ for
some scalar $\,c$, so that (\ref{gvs}) proves the first part of the assertion, 
since $\,\rho(u,\,\cdot\,)=c\hs\xi(u)\hs\xi$. When
$\,\mathrm{rank}\hskip1.2pt\,\rho=2$, we may choose $\,v\,$ and $\,u\,$ 
for which $\,\xi\,$ and $\,\rho(u,\,\cdot\,)\,$ are linearly independent,
and then the final clause of the proposition follows, again, from (\ref{gvs}).

We will later need the fact that, due to the first part of (\ref{sez}), 
\begin{equation}\label{cod}
\mathrm{the\ Ric\-ci\ tensor\ of\ any\ ECS\ manifold\ satisfies\ the\
Co\-daz\-zi\ equation,}
\end{equation}
since $\,W\nnh\nh$, being parallel, has zero divergence which, via the
differential Bian\-chi identity, always implies the Co\-daz\-zi
equation for the Schou\-ten tensor.

\section{The local structure for {\rm(I)} and {\rm(II)}}\label{ls}
\setcounter{equation}{0}
In a class of Ric\-ci-re\-cur\-rent
ECS manifolds $\,(M\nh,g)\,$ of dimensions $\,n\ge4$, 
constructed by Wi\-told Roter \cite{roter} in 1974, $\,M\,$ is an open set in 
$\,\bbR\nh^n$ and, with $\,x^1\nh,\dots,x^n$ denoting the Cartesian
coordinates and the indices $\,\lambda,\mu,\nu\,$ ranging over 
$\,2,\dots,n-1$, the pos\-si\-bly-non\-ze\-ro components of the metric
$\,g\,$ are those algebraically related to 
$\,g_{1\nh1}\w=[\phi\hs g_{\lambda\mu}\w+a_{\lambda\mu}\w]x^\lambda x^\mu\nh$,
$\,g_{1n}\w=1$, and $\,g_{\lambda\mu}\w$. (We call them the {\it
essential components\/} of $\,g$.) Here $\,\phi\,$ is a
nonconstant function of $\,t=x^1$
and $\,[g_{\lambda\mu}\w],\,[\hs a_{\lambda\mu}\w]$ are 
symmetric $\,(n-2)\times(n-2)\,$ matrices of constants such that
$\,\det\hs[g_{\lambda\mu}\w]\ne0\,$ and 
$\,g^{\lambda\mu}a_{\lambda\mu}\w=0$, while
$\,[\hs a_{\lambda\mu}\w]\ne0$, where, as usual, 
$\,[g^{\lambda\mu}]=[g_{\lambda\mu}\w]^{-\nnh1}\nh$. 
Then -- see \cite[proof of Theorem 3]{roter} -- 
the reciprocal metric, the Le\-vi-Ci\-vi\-ta connection, and the curvature,
Ric\-ci and Weyl tensors have the essential components
$\,g^{1n}\nh=1$, $\,g^{nn}\nh=-g_{1\nh1}\w$, $\,g^{\lambda\mu}\nh$,
$\,\vg_{\hskip-2.7pt1\nh1}^{\hs\lambda}
=-g^{\lambda\mu}\partial\nh_\mu\w g_{1\nh1}\w/2$, 
$\,\vg_{\hskip-2.7pt1\nh1}^{\hs n}=\partial\nh_1\w g_{1\nh1}\w/2$,
$\,\vg_{\hskip-2.7pt1\nh\lambda}^{\hs n}=\partial\nh_\lambda\w g_{1\nh1}\w/2$,
$\,R_{1\lambda\mu1}\w=\phi\hs g_{\lambda\mu}\w+a_{\lambda\mu}\w$, 
$\,R_{1\nh1}\w=(2-n)\hh\phi$, and
$\,W\hskip-2.3pt_{1\lambda\mu1}\w=a_{\lambda\mu}\w$, 
the sign convention being such that 
$\,R\hn_{ij}\w=R\hn_{ikj}\w{}^k\nh$.

As pointed out in \cite{derdzinski-terek-cm} and \cite{terek}, in any 
$\,(M\nh,g)\,$ as above, all $\,2$-forms
$\,\zeta=W(v,v'\nh,\,\cdot\,,\,\cdot\,)$ lie, at each point,  
in the span of $\,\zeta_\lambda\w
=W(\partial\nh_1\w,\partial\nh_\lambda\w,\,\cdot\,,\,\cdot\,)
=a_{\lambda\mu}\w dx^\mu\wedge dx^1\nh$, where $\,\lambda=2,\dots,n-1$. As 
$\,[\hs a_{\lambda\mu}\w]\ne0$, the condition 
\[
0=\zeta_\lambda\w\wedge\xi
=-a_{\lambda\mu}\w dx^1\wedge dx^\mu\wedge(\xi_\nu\w dx^\nu\nh
+\xi_n\w dx^n)\mathrm{\,\ for\ all\ }\,\,\lambda=2,\dots,n-1
\]
is equivalent to $\,\xi_n\w=0$ and 
$\,a_{\lambda\mu}\w\xi_\nu\w=a_{\lambda\nu}\w\xi_\mu\w$.

Depending on
whether $\,\mathrm{rank}\hs[\hs a_{\lambda\mu}\w]\ge2$ or 
$\,\mathrm{rank}\hs[\hs a_{\lambda\mu}\w]=1$, this amounts to
$\,\xi_2\w=\ldots=\xi_n\w=0\,$ or, respectively, to requiring that
$\,\xi_n\w=0$ and 
$\,(\xi_2\w,\dots,\xi_{n-1}\w)$ be a multiple of some/every nonzero row of
$\,[\hs a_{\lambda\mu}\w]$. Thus, for $\,d\,$ as in (\ref{npd}-a). with
$\,\xi_1\w$ completely arbitrary,
{\it in the former case\/ $\,d=1\,$ and in the latter\/ $\,d=2$}.
\begin{remark}\label{point}
In \cite{derdzinski-roter-09} the case $\,d=2\,$ of the 
above italicized phrase was mis\-identified as having $\,d=1$, and hence
representing the type (I) in the Introduction, instead of (II).
The error was repeated, by citing 
\cite{derdzinski-roter-09}, in several further papers. A list of the
required corrections of all the affected papers is provided in 
\cite{derdzinski-terek-cm}.
\end{remark}
\begin{remark}\label{clsfi}
Roter also showed \cite[Theorem 3]{roter} that
all Ric\-ci-re\-cur\-rent ECS manifolds, at points where the Ric\-ci tensor
$\,\rho\,$ and $\,\nabla\nnh\rho\,$ are both nonzero, arise locally, up
to isometries, from the above construction.
\end{remark}
\begin{remark}\label{ricci}
For $\,(M\nh,g)\,$ as above, since
$\,g_{in}\w=\delta_{1i}\w$ and $\,\vg_{\hskip-2.7ptin}^{\hs j}=0\,$ for all
$\,i,j=1,\dots,n$, the coordinate vector field $\,v=\partial\nh_n\w$ is null
and parallel, while $\,g(v,\,\cdot\,)=dt$, and so the Ric\-ci tensor
$\,\rho\,$ has the form $\,\rho=(2-n)\hh\phi\hh\,dt\otimes dt$.
\end{remark}
\begin{remark}\label{lchom}Our $\,(M\nh,g)\,$ is locally homogeneous whenever
\begin{equation}\label{fet}
\phi=\ve\hh(t-c)^{-\nh2}\nh\mathrm{,\hs\ where\ }\,\ve\ne0\,\mathrm{\ and\
}\,c\,\mathrm{\ are\ real\ constants,}
\end{equation}
and, in terms of the inner
product $\,\langle\hs\cdot\,,\hs\cdot\hs\rangle\,$ in
$\,\bbR\hn^{n-2}$ and the linear en\-do\-mor\-phism $\,A$ of 
$\,\bbR\hn^{n-2}$ represented by the matrices
$\,[g_{\lambda\mu}\w]\,$ and $\,[\hs a_{\lambda\mu}\w]$,
\begin{equation}\label{bab}
\begin{array}{l}
\mathrm{for\ every\ }\hs q\in(0,\infty)\,
\mathrm{\ there\ exists\ a\ linear\
}\langle\hs\cdot\,,\hs\cdot\hs\rangle\hyp\\
\mathrm{isometry\ }B\nh:\nh\bbR\hn^{n-2}\nh\nnh\to\bbR\hn^{n-2}\mathrm{\ with\ 
}B\nh AB^{-\nnh1}\nnh=q^2\nh\nnh A.
\end{array}
\end{equation}
See \cite[the lines before Remark 7.4]{derdzinski-terek-tc}. 
One always has (\ref{bab}) when 
$\,\mathrm{rank}\hs[\hs a_{\lambda\mu}\w]=1$, that is, $\,d=2\,$ (see the
paragraph preceding Remark~\ref{point}). In fact, as the nonzero
trace\-less 
$\,\langle\hs\cdot\,,\hs\cdot\hs\rangle$-self-ad\-joint rank-one linear
en\-do\-mor\-phism $\,A\,$ equals $\,\pm\langle u,\,\cdot\,\rangle u\,$ for
some $\,\langle\hs\cdot\,,\hs\cdot\hs\rangle$-null vector $\,u\ne0$, 
we get (\ref{bab}) for $\,B\,$ with
$\,(Bu,Bv,Bw)=(qu,q^{-\nnh1}\nh v,w)$ whenever $\,v\,$ is a fixed null
vector having $\,\langle u,v\rangle=1\,$ and 
$\,\langle u,w\rangle=\langle v,w\rangle=0$.
\end{remark}


\section{Proof of Theorem~\ref{maith}}\label{pt}
\setcounter{equation}{0}
We need the following lemma, cited verbatim from
\cite[Lemma 3.3]{derdzinski-terek-tc}. Here an $\,m$-ar\-gu\-ment operation
$\,\varPi\,$ is any mapping associating, with any ordered $\,m$-tuple 
$\,(\psi_1\w,\dots,\psi_m\w)\,$ of functions 
$\,X\to\bbR$, a function $\,\varPi(\psi_1\w,\dots,\psi_m\w):X\to\bbR$. 
\begin{lemma}\label{basis}Let a vector space\/ $\,\mathcal{F}$ of functions\/
$\,X\to\bbR\,$ on a set $\,X$ have a positive finite dimension
$\,m$. If\/ $\,X$ is closed both under the ab\-so\-lute-val\-ue operation\/
$\,\psi\mapsto|\psi|\,$ and under some\/ $\,m$-ar\-gu\-ment operation\/
$\,\varPi$ sending any\/ $\,\psi_1\w,\dots,\psi_m\w$
to a nonnegative function\/
$\,\varPi(\psi_1\w,\dots,\psi_m\w)$ which has the same 
zeros as the product $\,\psi_1\w\nh\ldots\hs\psi_m\w$,
then there exist a proper subset\/ $\,X\nh_0\w$ of\/ $\,X\nnh$, a
partition\/ $\,\{X\hskip-2pt_j\w\}_{j=1}^m$ of\/
$\,X\nh\smallsetminus X\nh_0\w$ and a basis\/
$\,\chi_1\w,\dots,\chi_m\w$ of\/ $\,\mathcal{F}\hn$ such
that\/ $\,\chi\nnh_j\w>0\,$ on\/
$\,X\hskip-2pt_j\w$ and\/ $\,\chi\nnh_j\w=0\,$ on\/
$\,X\nh\smallsetminus X\hskip-2pt_j\w$ for
every\/ $\,j=1,\dots,m$. In other words, some basis\/ 
$\,\chi_1\w,\dots,\chi_m\w$ of\/ $\,\mathcal{F}\,$ consists of nonnegative
functions with pairwise disjoint supports, the word `support\hn' meaning here
the complement of the zero set.  
\end{lemma}
A co\-di\-men\-sion-one in\-te\-gra\-ble distribution $\,\mathcal{V}\hs$ on a 
manifold $\,M\,$ is said to have the {\it dichotomy property\/}
\cite{derdzinski-cw} if every compact leaf $\,L\,$ of $\,\mathcal{V}\hs$ has a 
neighborhood $\,\,U$ in $\,M\,$ such that the leaves of $\,\mathcal{V}\hs$
intersecting $\,\,U\nh\nnh\smallsetminus\nh L\,$ are either all noncompact, or 
they are all compact and some neighborhood of $\,L\,$ in $\,M\,$
is a union of leaves of $\,\mathcal{V}$ and 
can be dif\-feo\-mor\-phic\-al\-ly identified with $\,\bbR\nh\times L\,$ 
so as to make $\,\mathcal{V}\,$ the $\,L\,$ factor distribution.
(By a neighborhood of a set we mean an open set containing it.)

According to \cite[Proposition 6.1]{derdzinski-pc},
a trans\-ver\-sal\-ly o\-ri\-ent\-able 
co\-di\-men\-sion-one in\-te\-gra\-ble distribution on a manifold $\,M\,$
has the dichotomy property whenever some tor\-sion\-free connection
on $\,M\,$ is $\,\mathcal{V}$-pro\-ject\-a\-ble. 
Thus, in view of  Proposition~\ref{pctbl},
\begin{equation}\label{dch}
\mathrm{under\ the\ hypotheses\ of\  
Theorem~\ref{maith},\ }\,\mathcal{L}\nh^\perp\nh\mathrm{\ has\ the\
dichotomy\ property.}
\end{equation}
As we show below, then also, with $\,\mathcal{V}\nh=\mathcal{L}\nh^\perp\nnh$,
\begin{equation}\label{sec}
\mathcal{V}\,\mathrm{\ has\nh\ a\nh\ compact\nh\ leaf\nh\
realizing\nh\ the\ second\nh\ case\nh\ of\nh\ the\nh\ dichotomy\nh\ property.}
\end{equation}
We devote most of this section to proving (\ref{sec})
for $\,\mathcal{V}\nh=\mathcal{L}\nh^\perp\nnh$, using some steps similar 
to those of the argument in 
\cite{derdzinski-terek-tc} that eventually led 
to \cite[Theorem A]{derdzinski-terek-tc}.

First, by (\ref{imr}) and Proposition~\ref{rveqz}, 
the Le\-vi-Ci\-vi\-ta connection $\,\nabla\nh$ induces a {\it flat
connection\/} in $\,\mathcal{L}$. On the 
pseu\-do\hs-Riem\-ann\-i\-an universal covering of $\,(M\nh,g)$, 
which we denote by $\,(\hm\nh,g)$, the pull\-back
$\,\widehat{\mathcal{L}}\,$ of $\,\mathcal{L}\,$ thus
has a global nonzero parallel section $\,v$, so that
$\,g(v,\,\cdot\,)=dt\,$ for some function $\,t:\hm\to\bbR\,$ without critical
points, and -- due to (\ref{imr}) and (II) in the Introduction -- for
the Ric\-ci tensor $\,\rho\,$ of $\,(\hm\nh,g)$,
\begin{equation}\label{rcf}
\begin{array}{rl}
\mathrm{a)}&\rho=(2-n)\hh\phi\hh\,dt\otimes dt\mathrm{,\ with\
}\,\phi:\hm\to\bbR\,\mathrm{\ and\ }\,\,\phi\ne0\,\mathrm{\ somewhere,}\\
\mathrm{b)}&g\,\mathrm{\ determines\ }\,dt\,\mathrm{\ uniquely\ up\ to\
constant\ factors,}\\
\mathrm{c)}&dt\,\mathrm{\ is\
parallel,}\hskip60pt\mathrm{d)}\hskip6pt\mathrm{Ker}\,dt
=\widehat{\mathcal{L}}^\perp\nnh,\\
\mathrm{e)}&\mathrm{by\ (\ref{cod}), \
}\,\phi\,\mathrm{\ is,\ locally,\ a\ function\ of\ }\,t.
\end{array}
\end{equation}
Let $\,\mathcal{F}\hs$ be the vector space of all
continuous functions $\,\psi:\hm\to\bbR\,$ which are, locally,
functions of $\,t$, such that, the $\,1$-form $\,\psi\,dt\,$ is 
$\,\Gm\nh$-in\-var\-i\-ant for the deck transformation group 
$\,\Gm\subseteq\mathrm{Isom}\hh(\hm\nh,g)$. Thus, we have 
the linear operator $\,P\nnh:\mathcal{F}\to H^1\nh(M\nh,\hs\bbR)$ sending
$\,\psi\,$ to the co\-ho\-mol\-o\-gy class of $\,\psi\,dt\,$ treated, due to
its $\,\Gm\nh$-in\-var\-i\-ance, as a closed continuous $\,1$-form on
$\,M\nh$. Closedness means here being equal, locally, to the differential of
a $\,C^1$ function, which is the case for $\,\psi\,dt\,$ due to the local
dependence of $\,\psi\,$ on $\,t$, and it leads, as pointed out
in \cite[Section 8]{derdzinski-terek-tc}, to a well-de\-fin\-ed
co\-ho\-mol\-o\-gy class. Furthermore,
\begin{equation}\label{fin}
|\phi|^{1/2}\nnh\in\mathcal{F}\nh\mathrm{\ and\
}|\dot\phi|^{1/3}\in\mathcal{F}\nh\mathrm{,\ with\ 
}\,(\hskip2.3pt)\hskip-1.8pt\dot{\phantom o}\nh=\hs d/dt.
\end{equation}
Namely, due to (\ref{rcf}-a) -- (\ref{rcf}-b),  
every deck transformation $\,\gamma\in\Gm\,$ multiplies $\,dt$ by $\,q\,$
and $\,\phi\,$ by $\,q^{-\nh2}$ for some
$\,q=q(\gamma)\in\bbR\smallsetminus\{0\}$, and (\ref{fin}) follows. Also,
\begin{equation}\label{inf}
\mathrm{under\ the\ assumptions\ of\ Theorem~\ref{maith},\
}\,\mathcal{F}\,\mathrm{\ is\ in\-fi\-nite}\hyp\mathrm{di\-men\-sion\-al.}
\end{equation}
To prove (\ref{inf}),
suppose that $\,\dim\mathcal{F}\nh<\infty$, with the goal of
deriving a contradiction. 
We may now apply Lemma~\ref{basis} to $\,X=M\nh$, our 
vector space $\,\mathcal{F}\nh$, and the $\,m$-ar\-gu\-ment operation 
$\,\varPi\,$ sending $\,\psi_1\w,\dots,\psi_m\w$ to the
product of powers of the absolute values
$\,|\psi_1\w|,\dots,|\psi_m\w|\,$ with any fixed
positive exponents adding up to $\,1\,$ (for instance, the geometric mean of
the absolute values). Due to (\ref{fin}),
on each of the open sets $\,X\hskip-2pt_j\w\subseteq M\,$ obtained in
Lemma~\ref{basis},
$\,|\phi|^{1/2}$ and $\,|\dot\phi|^{1/3}$ are constant multiples of the
$\,j\hh$th function $\,\chi\nnh_j\w$ from the basis
$\,\chi_1\w,\dots,\chi_m\w$ of $\,\mathcal{F}\nh$, which
easily gives $\,(|\phi|^{-\nnh1/2})\hskip-1.2pt\ddot{\phantom o}\nh=0$
wherever $\,\phi\ne0$. Consequently,
\begin{equation}\label{nez}
\phi\dot\phi\ne0\,\,\mathrm{\ and\
}\,\,(|\phi|^{-\nnh1/2})\hskip-1.2pt\ddot{\phantom o}\nh=0\,\,\mathrm{\
everywhere\ in\ }\,\hm\nh.
\end{equation}
In fact, let $\,\psi=\phi\,$ (or, $\,\psi=\dot\phi$), so
that, by (\ref{rcf}-a) and (\ref{rcf}-c), $\,\psi\ne0\,$ somewhere, or else
constancy of $\,\phi\,$ would lead to local symmetry of $\,g$.  
If the zero set of $\,\psi$ were nonempty, it would have a boundary point
with a connected neighborhood $\,\,U$ such that the levels of
$\,t:U\nh\to\bbR\,$ are all connected, making $\,\psi:U\nh\to\bbR\,$ {\it
globally}, on $\,\,U\nh$, a function of $\,t$. Then a maximal open
sub\-in\-ter\-val $\,I\hn'$ of the range interval $\,I\nh=t(U)\,$ with 
$\,|\psi|>0\,$ on $\,I\hn'$ would have to
coincide with $\,I\nh$, for otherwise a finite endpoint $\,c\,$ of 
$\,I\hn'$ would lie in $\,I\nh$. For $\,\psi=\phi$, the linear function 
$\,|\phi|^{-\nnh1/2}$ would then have a finite limit at $\,c$, 
despite the fact that, as $\,I\hn'$ is maximal, $\,\phi(c)=0$, and so 
the zero set of $\,\phi\,$ has no boundary points, proving that
$\,\phi\ne0\,$ everywhere. Now let $\,\,U\nh,I\nh,I\hn'$ and $\,c\,$ be
chosen as above for $\,\psi=\dot\phi$. Since
$\,\phi:U\nh\to\bbR\smallsetminus\{0\}\,$ is globally, on $\,\,U\nh$, a
function of $\,t$, and
$\,(|\phi|^{-\nnh1/2})\hskip-1.2pt\ddot{\phantom o}\nh=0$, it follows that
$\,\phi\,$ is, on $\,\,U\nh$, either constant, or given by (\ref{fet}),
making $\,\dot\phi\,$ either identically zero, or
nonzero everywhere, contrary to our choice of $\,\,U\,$ for
$\,\psi=\dot\phi$. Now (\ref{nez}) follows.

Next, in view of (\ref{rcf}-a), (\ref{rcf}-c) and (\ref{nez}), still
under the assumption that $\,\dim\mathcal{F}<\infty$, 
both $\,\rho\,$ and $\,\nabla\nnh\rho\,$ are nonzero everywhere. 
Remarks~\ref{clsfi} and ~\ref{lchom}, along with
(\ref{nez}), thus imply local
homogeneity of $\,(M\nh,g)$, contrary to the hypotheses of
Theorem~\ref{maith}. This is the contradition needed to establish (\ref{inf}). 

Due to (\ref{inf}) and compactness of $\,M\nh$, our
linear operator $\,P\nnh:\mathcal{F}\to H^1\nh(M\nh,\hs\bbR)\,$ is
noninjective and we may fix $\,\psi\in\mathcal{F}\smallsetminus\{0\}\,$ lying
in its kernel, so that $\,\psi\,dt\,$ treated as a $\,1$-form on $\,M\,$
equals $\,d\mu\,$ for some nonconstant $\,C^1$ function $\,\mu\,$ on $\,M\nh$.
Hence (\ref{sec}) follows from (\ref{rcf}-d) and Sard's theorem
\cite[Theorem 1.3 on p.\ 69]{hirsch} which, for reasons stated in
\cite[Remark 9.2]{derdzinski-terek-tc}, may be applied in this case 
even though the function $\,\mu\,$ 
is only of class $\,C^1\nnh$. The
leaves of $\,\mathcal{V}\nh=\mathcal{L}\nh^\perp\nnh$ in question are
provided here by connected components of suitable levels of $\,\mu$.

Theorem~\ref{maith} is now a trivial consequence of (\ref{dch}) -- (\ref{sec}) 
and \cite[Theorem 4.1]{derdzinski-terek-tc}.

\section{The local structure for {\rm(III)} and {\rm(IV)}}\label{lt}
\setcounter{equation}{0}
As shown in \cite[Sect.\,21]{derdzinski-roter-pf}, see also 
\cite[Sect.\,3]{derdzinski-roter-09} and 
\cite[Sect.\,3]{derdzinski-roter-gp}, the following construction always
leads to ECS manifolds $\,(M\nh,g)\,$ with $\,d=2\,$ in (\ref{npd}) and,
conversely, every such manifold arises, locally, up to an isometry, from
this construction.

Let there be given a projectively flat 
tor\-sion\-free connection $\,\mathrm{D}\,$ on a surface $\,\varSigma$
with a $\,\mathrm{D}$-par\-al\-lel area form $\,\alpha\,$ and a
non\-par\-al\-lel Ric\-ci tensor
$\,\ri^{\hs\mathrm{D}}\nnh$, 
an integer $\,n\ge4$, a sign factor $\,\ve=\pm1$, a real vec\-tor space
$\,V\nh$ of dimension $\,n-4$, a pseu\-\hbox{do\hs-}Euclid\-e\-an inner 
product $\,\langle\hs\cdot\,,\hs\cdot\hs\rangle\,$ on $\,V\nnh$, and
a symmetric $\,(2,0)\,$ tensor field $\,T\hn$ on $\,\varSigma\,$ with 
$\,\hs\mathrm{div}{}^{\hs\mathrm{D}}
(\mathrm{div}{}^{\hs\mathrm{D}}T)\,
+\,(\hh\ri^{\hs\mathrm{D}}\nnh,T\hh)=\hh\ve$, which
in coordinates reads  
$\,T^{jk}{}\nh\nnh_{,\hs jk}\w+T^{jk}R\nh_{jk}\w=\hs\ve$.
Locally, such $\,T\,$ always exists. We now set
\begin{equation}\label{hgt}
(M\nh,g)\,=\,(\tab\,\times\,\mv,\,\,h^{\mathrm{D}}\hskip-1.9pt-2\vp+\gm
-\theta\ri^{\hs\mathrm{D}}).
\end{equation}
Here $\,\vp\,$ is the symmetric $\,(0,2)\,$ tensor field on $\,\varSigma\,$ 
corresponding to $\,T\hn$ via $\,\alpha\,$ (in coordinates: 
$\,\vp\nh_{jk}\w=\alpha\hn_{jp}\w\hh\alpha_{kq}\w T^{\hs pq}$), 
$\,h^{\mathrm{D}}$ denotes the Patter\-son\hs-\nh Walk\-er 
Riemann extension metric on the total space $\,\tab$, associated with
$\,\mathrm{D}$, while $\,\gm\,$ and $\,\theta\hs$ are the constant
\prc\ on $\,V$ provided by the inner product
$\,\langle\hs\cdot\,,\hs\cdot\hs\rangle\,$ and the function 
$\,V\nh\to\bbR\,$ with $\,\theta(v)=\lg v,v\rg$. In (\ref{hgt}) 
functions and $\,(0,2)\,$ tensor fields on $\,\varSigma,\,\tab\,$ or 
$\,V\nh$ are identified
with their pull\-backs to $\,\tab\hn\times \mv\nnh$. Furthermore,
\begin{equation}\label{hwe}
\mathrm{one\ has\ \,(\ref{weo})\,\ for\ our\ }\,\ve\,\mathrm{\ and\ the\
pull\-back\ }\,\omega\,\mathrm{\ of\ }\,\alpha\,\mathrm{\ to\
}\,\tab\hn\times V\nnh.
\end{equation}
It is well known -- see, e.g.,
\cite[(b),\hs(d) on p.\,567 and Theorem 5.1]{derdzinski-roter-pf} --
that locally, up to equivalence, triples $\,(\varSigma,\mathrm{D},\alpha)\,$
as above 
stand in a one-to-one correspondence with surfaces $\,S$, transverse
to all lines
through $\,0$, in a fixed three-di\-men\-sion\-al real vector space $\,Y\nh$
with a fixed volume form $\,\varOmega$,
so that $\,\mathrm{D}\,$ corresponds to 
the cen\-tro\-af\-fine connection. The requirement that
the Ric\-ci tensor $\,\ri^{\hs\mathrm{D}}\hn$ be non\-par\-al\-lel
amounts \cite[Theorem 6.1]{derdzinski-roter-pf} to excluding some specific
types of quadric surfaces $\,S$. Furthermore, according to
\cite[Theorems 6.2 and 17.4(v)]{derdzinski-roter-pf}
\begin{equation}\label{rcr}
\begin{array}{l}
(M\nh,g)\,\mathrm{\nh\ in\ (\ref{hgt})\ is\ Ric\-ci}\hyp\mathrm{re\-cur\-rent\ 
if\ and\ only\ if\ }\nh\,S\,\nh\mathrm{\ is\ a\ cy}\hyp\\
\mathrm{linder,\hn\ that\hn\ is,\hn\ a\hn\ union\hn\ of\hn\
mutually\hn\ parallel\hn\ line\hn\ segments.}
\end{array}
\end{equation}
On the other hand, 
combining \cite[Theorem 17.4(ii)]{derdzinski-roter-pf} with Opozda's result 
\cite[Theorem 1]{opozda-ic}, \cite[Theorem 6.1]{opozda-ad} 
we see that, for the Ric\-ci tensor $\,\rho\,$ 
of $\,(M\nh,g)$,
\begin{equation}\label{rkr}
\begin{array}{l}
\mathrm{rank}\hskip1.2pt\,\rho\hs\le\nh1\,\mathrm{\hs\ if\hs\ and\hs\
only\hs\ if\ }\hs\,S\mathrm{,\ at\hs\  generic\hs\ points,}\\
\mathrm{is\nh\ a\nh\ cylinder,\nnh\ a\nh\ cone,\nnh\ or\nh\
a\nh\ tangential\nh\ developable.}
\end{array}
\end{equation}
The simple connectivity assumption in the next theorem is satisfied
when we replace $\,M\,$ by a suitable small neighborhood of any given point,
and then the composite projection 
$\,M\nh=\tab\times\mv\nh\to\tab\to\varSigma\,$ in (\ref{hgt}), denoted
by $\,\pi$, is realized as a rank-two mapping $\,\pi:M\nnh\to Y\nh$ into a
$\,3$-space $\,Y\nnh$, that is, locally, a sub\-mer\-sion onto a surface
$\,S\,$ in $\,Y\nnh$, which may be identified with $\,\varSigma$.
\begin{theorem}\label{prjct}
For a simply connected ECS manifold\/
$\,(M\nh,g)\,$ with\/ $\,d=2\,$ in\/ {\rm(\ref{npd}-a)}, the
vector space\/ $\,Y\nnh$ of all Kil\-ling fields tangent to\/ 
$\,\mathcal{D}\hs$ is three-di\-men\-sion\-al and one can choose the
rank-two mapping\/ $\,\pi:M\nnh\to Y\nh$ mentioned above so that it sends\/
$\,z\in M\,$ to the unique\/ $\,u\in Y\nnh$ realizing at\/
$\,z\,$ the initial conditions\/ $\,u=0\,$ and\/ $\,\nabla\hn\zeta=\omega$,
where\/ $\,\nabla$ is the Le\-vi-Ci\-vi\-ta connection, 
$\,\zeta=g(u,\,\cdot\,)\,$ and\/ $\,\omega$ satisfies\/
{\rm(\ref{weo})}.

This\/ $\,\pi\,$ is constant along\/
$\,\mathcal{D}^\perp\nnh\nh$, and one may also think of\/ $\,\varSigma,\pi\,$
and\/ $\,\mathrm{D}$, locally, as a local leaf space of\/
$\,\mathcal{D}^\perp\nnh\nnh$, the corresponding projection, and the
connection on\/ $\,\varSigma$ arising due to the pro\-ject\-a\-bil\-i\-ty
of\/ $\,\nabla$ along\/ $\,\mathcal{D}^\perp\nnh$ stated in
Proposition\/~{\rm\ref{pctbl}}. Finally, $\,V$ may be naturally identified
with the space of parallel sections of\/
$\,\mathcal{D}^\perp\nnh\nnh/\mathcal{D}\hs$ for the flat connection 
induced by\/ $\,\nabla\nh$, and\/ 
$\,\langle\hs\cdot\,,\hs\cdot\hs\rangle\,$ with the inner product provided
by\/ $\,g$.
\end{theorem}
\begin{proof}According to \cite[Theorem 17.4]{derdzinski-roter-pf},
for the local leaf space $\,\varSigma\,$ of 
$\,\mathcal{D}^\perp\nnh\nh$, with the projected connection $\,\mathrm{D}$,
the $\,2$-form $\,\omega\,$ in (\ref{weo}) projects onto an area form
$\,\alpha$ and the triple $\,(\varSigma,\mathrm{D},\alpha)\,$ has the
properties listed at the beginning of this section. The mapping from
$\,\varSigma\,$ into the real $\,3$-space
$\,\mathrm{Ker}\,\mathcal{B}$, appearing in
\cite[Lemma 4.3]{derdzinski-roter-pf}, when composed with the projection
$\,M\nh\to\varSigma$, 
becomes our $\,\pi\,$ defined in the first part of the theorem since, by
\cite[Lemma 15.1]{derdzinski-roter-pf} the space 
$\,\mathrm{Ker}\,\mathcal{B}\,$ of \cite{derdzinski-roter-pf} corresponds,
via pull\-backs, to our $\,Y\nnh\nh$. 
Finally, flatness of the induced connection in
$\,\mathcal{D}^\perp\nnh\nnh/\mathcal{D}\hs$ follows since, for any
vectors fields $\,u,u'$ and sections $\,v,v'$ of $\,\mathcal{D}^\perp\nnh\nh$, 
\cite[Lemma 17.3(ii)]{derdzinski-roter-pf} gives 
$\,R(u,u'\nh,v,v')=0$, showing that $\,R(u,u')v\,$ is a
section of $\,\mathcal{D}$. 
\end{proof}
ECS metrics of the type (II) in the Introduction
have, at points where $\,\rho\,$ and $\,\nabla\nnh\rho\,$ are both
nonzero, two different local descriptions: one appearing in Section~\ref{ls},
the other of the form (\ref{hgt}), which leads to the obvious question of how
the two are related. The next theorem provides an answer, by expressing the
projection $\,\pi\,$ of Theorem~\ref{prjct} 
in terms of the data from Section~\ref{ls}.
\begin{theorem}\label{rktwo}
Let\/ $\,I\hs$ be the interval of the variable\/ $\,t=x^1$ in
Section\/~{\rm\ref{ls}}. Roter's metric of Section\/~{\rm\ref{ls}} with\/ 
$\,a_{\lambda\mu}\w$ chosen so as to have\/
$\,\mathrm{rank}\hs[\hs a_{\lambda\mu}\w]=1$, and hence\/
$\,a_{\lambda\mu}\w=-\ve p\nh_\lambda\w p_\mu\w$ for\/ $\,\ve=\pm1\,$
and\/ $\,\lambda=2,\dots,n-1$, is also of the form\/ {\rm(\ref{hgt})}, with
the composite projection\/ 
$\,M\nh=\tab\times\mv\nh\to\tab\to\varSigma$, again denoted by\/ $\,\pi$,
defined as follows. In terms of the plane\/ $\,P\hn$ of all solutions\/
$\,\psi:I\nh\to\bbR\,$ to the equation\/ 
$\,\ddot\psi=\phi\psi$, where\/  
$\,(\hskip2.3pt)\hskip-1.8pt\dot{\phantom o}\nh=\hs d/dt$, this\/ $\,\pi\,$ 
maps\/ $\,M\,$ into the vector space\/ $\,Y\nnh\nh=P\nnh\times\nnh\bbR\,$ 
by sending\/ 
$\,(t,x^2\nh,\dots,x^n)$ to $\,(\psi,p\nh_\lambda\w x^\lambda)\,$ 
for\/ $\,\psi\in P\hs$ realizing the initial
data\/ $\,(\psi,\dot\psi)=(0,1)\,$ at\/ $\,t$. The cylinder mentioned 
in\/ {\rm(\ref{rcr})} is\/ $\,C\hn\times\bbR\subseteq P\nh\times\bbR$, for the
image\/ $\,C\,$ of the curve\/ $\,I\ni t\,\mapsto\psi\in P\nh$.
\end{theorem}
\begin{proof}
In Section~\ref{ls} we have the essential components
\begin{equation}\label{esc}
g^{\lambda\mu}\nh,\qquad
\vg_{\hskip-2.7pt1\nh1}^{\hs\lambda}=-\phi\hh x^\lambda\nh
+\ve g^{\lambda\mu}\nh p_\mu\w\hh p_\nu\w x^\nu\nh,\qquad
W\hskip-2.3pt_{1\lambda\mu1}\w=-\ve p\nh_\lambda\w p_\mu\w, 
\end{equation}
and $\,g^{1n}\nh,\,g^{nn}\nh$, $\,\vg_{\hskip-2.7pt1\nh1}^{\hs n}$,  
$\,\vg_{\hskip-2.7pt1\nh\lambda}^{\hs n}$, not needed here. This 
leads to (\ref{weo}) for $\,\omega=p\nh_\lambda\w dt\wedge dx^\lambda\nh$,
with $\,t=x^1\nnh$, and so the lines following (\ref{weo}) show that
$\,\mathcal{D}^\perp\nnh\nh=\mathrm{Ker}\,\hs\omega\,$ is the simultaneous
kernel of $\,dt$ and $\,p\nh_\lambda\w dx^\lambda\nh$.
As $\,g^{\lambda\mu}\nh p\nh_\lambda\w p_\mu\w\
=-\ve g^{\lambda\mu}a_{\lambda\mu}\w=0$,
any $\,1$-form $\,\hs\zeta\nnh\,$ with
$\,\zeta_1\w=\kappa-p\nh_\lambda\w x^\lambda\dot\psi(t)\,$ and
$\,(\zeta_\lambda\w,\zeta_n\w)=(p\nh_\lambda\w\psi(t),0)$, where
$\,\kappa\in\bbR\,$ and $\,\psi\in P\nh$, corresponds via $\,g\,$
to a Kil\-ling field tangent to $\,\mathcal{D}$, since the second
equality in (\ref{esc}) easily yields
\[
\zeta_{1,1}\w=\,\zeta_{1,\lambda}\w\nnh+\zeta_{\lambda,1}\w=\,\zeta_{1,n}\w
\nnh+\zeta_{n,1}\w=\,\zeta_{\lambda,\mu}\w\nnh+\zeta_{\mu,\lambda}\w
=\,\zeta_{\lambda,n}\w+\zeta_{n,\lambda}\w=\,\zeta_{n,n}\w=\,0.
\]
Thus, $\,P\nh\times\nnh\bbR$
is naturally isomorphic to the space of such Kil\-ling fields, while
our assertion is now immediate from Theorem~\ref{prjct}.
\end{proof}

\section{Realizability of the additional assumptions}\label{ra}
\setcounter{equation}{0}
Each of the types (I) -- (IV) in the Introduction is realized in every
dimension $\,n\ge4$. For (I) and (II) this is obvious from
the paragraph preceding Remark~\ref{point}, for the other two -- from
(\ref{rcr}) and (\ref{rkr}).

In every odd dimension $\,n\ge5\,$ there exist compact ECS manifolds,
constructed in \cite{derdzinski-terek-cl}, which satisfy 
the hypotheses, and hence the conclusion, of Theorem~\ref{maith}.
Namely, according to 
\cite[final paragraph of Appendix B]{derdzinski-terek-cl}, most of them 
are not locally homogeneous, 
while their pseu\-do\hs-Riem\-ann\-i\-an universal coverings,
introduced in \cite[Sect.\,3]{derdzinski-terek-cl}, form a special case
of the examples described in our Section~\ref{ls}, so that they have the
property (\ref{imr}) in view of Remark~\ref{ricci}.

\end{document}